\documentclass[a4paper]{article}

\usepackage[utf8]{inputenc}
\usepackage{lmodern}
\usepackage{amssymb,amsfonts,amsthm,amsmath,bbm,mathrsfs,aliascnt,mathtools,pifont}
\usepackage[english]{babel}
\usepackage[colorlinks]{hyperref}
\usepackage{tikz}
\usetikzlibrary{decorations}
\usetikzlibrary{decorations.pathreplacing}
\tikzset{individu/.style={draw,thick}}

\newcounter{dummy} \numberwithin{dummy}{section}
\newtheorem{theorem}[dummy]{Theorem}
\newtheorem{lemma}[dummy]{Lemma}
\newtheorem{proposition}[dummy]{Proposition}

\newtheorem{corollary}[dummy]{Corollary}
\newtheorem{remark}[dummy]{Remark}

\usepackage{bm} 
\usepackage{amsmath}
\usepackage{graphicx}

\usepackage{xcolor}
\usepackage{hyperref} 
\hypersetup{backref=true,       
    pagebackref=true,               
    hyperindex=true,                
    colorlinks=true,                
    breaklinks=true,                
    urlcolor= black,                
    linkcolor= blue,                
    bookmarks=true,                 
    bookmarksopen=false,
    filecolor=black,
    citecolor=green,
    linkbordercolor=blue
}
\def\MR#1{\href{http://www.ams.org/mathscinet-getitem?mr=#1}{MR#1}}

\usepackage{amsthm}
\usepackage{amsmath}
\usepackage{amsmath}
\usepackage{amssymb}
\usepackage{mathrsfs}
\usepackage{graphicx}
\usepackage{mwe}
\usepackage{subfig}
\usepackage{caption}
\usepackage{subcaption}
\usepackage{ucs}
\usepackage{yfonts}
\usepackage{bbm}
\usepackage{graphicx}
\usepackage{enumerate}
\usepackage{xifthen}
\usepackage{upgreek} 
\usepackage{stmaryrd} 
\usepackage{xcolor}
\usepackage{mathrsfs}
\usepackage{bm} 
\usepackage{mathabx} 
\usepackage{geometry}
\usepackage{indentfirst}
\usepackage{enumitem}
\usepackage{hyperref}

\usepackage{tcolorbox} 

\numberwithin{equation}{section}

\makeatletter \newcommand\mathof[1]{{\operator@font#1}} \makeatother

\title{Random walk with relocation around its\\running maximum}
\author{Zheng Fang\thanks{Institute of Mathematics, University of Zurich, Zurich, Switzerland. \href{mailto: zheng.fang@math.uzh.ch}{zheng.fang@math.uzh.ch}}}
\vspace{-1cm}
\date{}
\begin{document}

\maketitle

\begin{abstract}
   We study a random walk $(S_n)_{n\geq0}$ on $\mathbb{Z}$ with general step sizes and relocation sizes around its running maximum. At each time, the walker either takes an independent step $X$ or relocates to $M_n-R$, where $M_n:=\max_{0\leq k\leq n}S_k$. We identify sharp moment conditions for the weak and strong laws of large numbers of $S_n$, with limiting speed $v$. When $X^+$ and $R^-$ have finite second moments, the fluctuations of $S_n$ around $vn$ are of order $\sqrt{n}$ and converge to a Gaussian distribution. When these variables have a combined regularly varying tail of index $-\alpha$, the rescaled fluctuations of $S_n$ around $vn$ converge to a spectrally positive $\alpha$-stable law for $\alpha\in(1,2)$. For $\alpha\in(0,1)$, the rescaled position converges without centering to an $\alpha$-stable subordinator at time one.
\end{abstract}

\section{Introduction}
\label{sec:introduction}

Nature rarely searches in a straight line. An ant leaves its nest, wanders through uncertain ground, and returns home before setting out once more \cite{LechevalRobinsonMann2024}. But home need not be the only point of return. Imagine a forager who leaves a marker at the furthest edge it has explored. After an unpromising search, it returns to around this marker and carries on from there. As the explored territory expands, the marker moves with it, so the search retains the ground already gained. This image motivates to study random walk with relocation around the running maximum.

Stochastic resetting reboots a random walk so it starts again from a prescribed location, which can alter its
long-time behaviour. A diffusing particle that is returned to a fixed point at a constant rate approaches a nonequilibrium stationary distribution \cite[Equation (2)]{EvansMajumdar2011}. Resetting can also make the mean time to reach a target finite. There is an optimal resetting rate that minimizes this mean time \cite[Equation (8)]{EvansMajumdar2011}. For a broad overview of stochastic resetting, see \cite{EvansMajumdarSchehr2020}. In this classical setting, the reset location is fixed in advance and does not depend on the past trajectory.

The reset site can also be chosen from the history of the path. In the preferential-relocation model of Boyer and Solis-Salas \cite{BoyerSolisSalas2014}, the walker relocates to a previously visited site. Sites visited more often are more likely to be selected. After $n$ steps, the walker is typically at a distance of order $\sqrt{\log n}$ from its starting point. This is much smaller than the usual order $\sqrt{n}$ for a simple random walk. Boyer and Pineda \cite{BoyerPineda2016} extended the model by allowing the steps between relocations to have a heavy tail of index $\alpha$. After an appropriate rescaling, the walker’s position converges in distribution to an $\alpha$-stable law. Mailler and Uribe Bravo \cite{MaillerUribeBravo2019} developed a broader framework for preferential relocation that allows to have Markov process between relocations. They used weighted random recursive trees to derive general limit theorems. Boci and Mailler \cite{BociMailler2023} later established a quenched large-deviation principle for a related class of processes whose relocation sites are chosen from their past. 

Relocation to the running maximum uses the past in a different way. The walker remembers only the furthest position it has reached. The original reset-to-maximum model was introduced in \cite[Equation (2) and (3)]{MajumdarSabhapanditSchehr2015}. When the walker is below its current maximum, it relocates to the maximum with probability $r\in (0,1)$. If no reset occurs, it takes $\pm 1$ step with equal probability. When the walker is at the maximum, it always takes $\pm 1$ step with probability $1/2$. They derived exact generating functions for the position and the maximum of the random walk. For each fixed $r>0$, their means grow linearly at the same speed, so are their variances. They further showed that the law of the gap between the maximum and the position of the random walk converges to a stationary distribution, which also plays a central role in our work. In the end, they studied the large-deviation regime of the gap, where gap is of order $n$, and they discovered a phase transition in its rate function \cite[Equation (25)]{MajumdarSabhapanditSchehr2015}.

Later, \cite{CanDoanNguyen2021} used renewal theory methods to prove rigorously the law of large numbers and central limit theorems for the position and the running maximum in the same model as in \cite{MajumdarSabhapanditSchehr2015}. They also studied the case where the reset probabilities decrease polynomially with time and identified a phase transition in the growth rate of the expected position and the expected maximum.

The present paper takes the model considered in \cite[Section 3.1]{CanDoanNguyen2021} and allows general integer-valued steps and random relocation positions on either side of the running maximum. With a fixed relocation probability, we identify sharp moment conditions for the weak and strong laws of large numbers, prove a central limit theorem, and establish stable limits in the heavy-tailed regime. 

Let $(B_n)_{n\geq1}$, $(X_n)_{n\geq1}$, and $(R_n)_{n\geq1}$ be mutually independent sequences.  The $B_n$ are i.i.d.\ Bernoulli variables with parameter $p\in (0,1)$ and $(X_n)_{n\geq1}$ and $(R_n)_{n\geq1}$ are i.i.d. sequences of random variables on $\mathbb{Z}$. Starting from $S_0:=0$, define the position of the random walk and its running maximum as
\begin{equation}\label{introduction-model}
S_{n+1}:=
\begin{cases}
S_n+X_{n+1},&B_{n+1}=1\\[1mm]
M_n-R_{n+1},&B_{n+1}=0
\end{cases}
\quad \text{and}\quad
M_n:=\max_{0\leq k\leq n}S_k
\end{equation}
When $B_{n+1}=1$, the walker takes the ordinary random-walk step $X_{n+1}$. When $B_{n+1}=0$, it relocates to $M_n-R_{n+1}$. Thus, it lands below $M_n$ if $R_{n+1}>0$, and beyond $M_n$ if $R_{n+1}<0$. Thus, a new maximum may be created at time $n+1$ either when $S_n+X_{n+1}>M_n$ or when a relocation occurs with $R_{n+1}<0$.

Continuous-time random walks with general step sizes and waiting times were studied in \cite{MendezCampos2016}. In their setting, each reset returns the walker to its starting point. Another two different reset rules were considered in \cite{DahlenburgChechkinSchumerMetzler2021}. In the first model, a random positive amount is subtracted from the position immediately before each reset. In the second, that position is multiplied by a random variable taking values in $[0,1)$ at the relocation. In particular, unlike our model of interest, both of which won't create new maximum at the relocations.

First, following \cite{CanDoanNguyen2021}, we consider the gap between
the running maximum and the position of the walker
\begin{equation*}
G_n:=M_n-S_n
\end{equation*}
For $x\in\mathbb{R}$, write $x^+:=\max\{x,0\}$ and $x^-:=\max\{-x,0\}$.

\begin{proposition}\label{prop:gap-markov}
The gap process $(G_n)_{n\geq0}$ is a time-homogeneous Markov chain
on $\mathbb{N}_0$, with recursion
\begin{equation}\label{eq:introduction-gap-recursion}
G_{n+1}=
\begin{cases}
(G_n-X_{n+1})^+,&B_{n+1}=1\\[1mm]
R_{n+1}^+,&B_{n+1}=0
\end{cases}
\end{equation}
\end{proposition}

Proposition \ref{prop:gap-invariant-law} in Section \ref{sec:gap-regenerative-structure} shows that the law of $G_n$ converges geometrically in total variation to a unique invariant probability measure. In particular, $(G_n)_{n\geq0}$ is tight.

Second, the relocation times provide a natural cycle decomposition of the path. Apart from the segment before the first relocation, each cycle begins with a relocation and ends immediately before the next one. Let $L_k$ be the duration of the $k$-th cycle. Let $Z_k$ be the increase of the running maximum during that cycle, including any increase caused by its initial relocation $R_k^-$, and from now on we call $Z_k$ the cycle reward. The pairs $(L_k,Z_k)_{k\geq 1}$ are i.i.d., and $L_k$ has a geometric distribution on $\mathbb{N}_{\geq 1}$ with parameter $1-p$. The total increase of the maximum is a sum of the cycle rewards $Z_k$, while the total time spent is a sum of the lengths $L_k$. Therefore, whenever $Z_1$ is integrable, the law of large numbers and the continuous mapping theorem give
\begin{equation*}
\frac{\sum_{k=1}^{m}Z_k}{\sum_{k=1}^{m}L_k}\xrightarrow[m\to\infty]{a.s.}\frac{\mathbb{E}(Z_1)}{\mathbb{E}(L_1)}
\end{equation*}
We denote this ratio which determines the linear growth rate of the running maximum as
\begin{equation}\label{eq:velocity-cycle-definition}
v:=\frac{\mathbb{E}(Z_1)}{\mathbb{E}(L_1)}= (1-p)\mathbb{E}(Z_1)
\end{equation}
After showing that the initial and incomplete current cycle are negligible on the linear scale, we obtain $M_n/n\to v$ almost surely. In Section \ref{sec:geometric-right-continuous}, we compute $\mathbb{E}(Z_1)$, and hence $v$, explicitly for geometric relocation distances and ordinary steps that move at most one unit to the right.

There are two ways in which the maximum can advance, a large positive ordinary step $X^+$ and a relocation $R^->0$. Since they govern the increase of the maximum, the integrability of $X^+$ and $R^-$ ensures the finiteness of $v$. While their counterparts, $X^-$ and $R^+$, move the walker further below the current maximum and hence enlarge the gap. To recover the position of the random walk from its maximum, we need to control the gap, namely $X^-$ and $R^+$. These additional conditions yield $G_n/n\to 0$ almost surely. Together, the four one-sided moment conditions are equivalent to the integrability of $X$ and $R$. We therefore obtain the following result.

\begin{theorem}[Strong law of large numbers]
\label{thm:strong-lln}
We have the following convergence to a finite limit
\begin{equation}
\label{eq:strong-lln-finite-limit}
\frac{S_n}{n}\xrightarrow[n\to\infty]{a.s.} v
\end{equation}
if and only if
\begin{equation}
\label{eq:strong-lln-iff-moments}
\mathbb{E}(|X|)<\infty,\quad\mathbb{E}(|R|)<\infty
\end{equation}
with $v$ given by \eqref{eq:velocity-cycle-definition}.
\end{theorem}
We also prove the weak law of large numbers for $S_n$ in Theorem \ref{thm:weak-lln}. Thanks to Proposition \ref{prop:gap-invariant-law}, we can show that the gap process is negligible in probability on every diverging scale, and this is at the core of the proof. Consequently, under any such normalization, the running maximum and the position of the walk have the same asymptotic growth rate.

The same observation is also crucial in understanding the fluctuation of the walk. Since the gap remains negligible on the diverging scale, no second-moment assumptions are needed for $X^-$ or $R^+$. It is therefore enough to impose square integrability conditions on $X^+$ and $R^-$. This leads to the next central limit theorem 
\begin{theorem}[Central limit theorem]\label{thm:central-limit-theorem}
Assume that
\begin{equation*}
\mathbb{E}((X^+)^2)<\infty,\quad\mathbb{E}((R^-)^2)<\infty
\end{equation*}
Let $v$ be defined by \eqref{eq:velocity-cycle-definition}, and set
\begin{equation*}
\sigma^2:=\operatorname{Var}(Z-vL)
\end{equation*}
Then
\begin{equation}\label{eq:clt-conclusion}
\frac{S_n-vn}{\sqrt{n}}\xrightarrow[n\to\infty]{(d)}\mathcal{N}\left(0,(1-p)\sigma^2\right)
\end{equation}
\end{theorem}

Next, we are interested in the moment conditions that are not covered by the law of large numbers or the central limit theorem. A large increase of the maximum can come from either a positive ordinary step or a relocation above the current maximum. Since these moves occur with probabilities $p$ and $1-p$, respectively, we define the mixture tail
\begin{equation*}
\overline{F}_{mix}(x):=p\mathbb{P}(X^+>x)+(1-p)\mathbb{P}(R^->x)
\end{equation*}
We assume that
\begin{equation}\label{introduction-regular-variation}
\overline{F}_{mix}(x)\sim x^{-\alpha}\ell(x),\quad \alpha\in(1,2)
\end{equation}
where $\ell$ is slowly varying. This assumption does not require both component tails to be regularly varying. For example, it holds if $\mathbb{P}(X^+>x)$ is regularly varying with index $-\alpha$ and
\begin{equation*}
\mathbb{P}(R^->x)=o\left(\mathbb{P}(X^+>x)\right)
\end{equation*}
or with the roles of $X^+$ and $R^-$ reversed.

Choose $x_0>0$ such that $\overline{F}_{mix}(x)>0$ for every
$x\geq x_0$, and set
\begin{equation*}
a_n:=\inf\left\{x\geq x_0:\overline{F}_{mix}(x)\leq\frac{1}{n}\right\}
\end{equation*}
which implies
\begin{equation}\label{introduction:stable-normalization}
n\overline{F}_{mix}(a_n)\xrightarrow{n\to\infty} 1
\end{equation}
Let $(\mathcal{S}_\alpha(t))_{t\geq0}$ denote the spectrally positive $\alpha$-stable L\'evy process whose characteristic function is given by, for every $t>0$
\begin{equation}
\label{introduction:stable-process-characteristic-function}
\mathbb{E}\left(e^{iu\mathcal{S}_\alpha(t)}\right)=\exp\left\{t\alpha\int_0^\infty\left(e^{iux}-1-iux\right)x^{-\alpha-1}\,\mathrm{d}x\right\},\quad u\in\mathbb{R}
\end{equation}
The integral is finite because $1<\alpha<2$. 

In this case, we have the following stable limit theorem
\begin{theorem}\label{thm:stable-limit-theorem}
Under the tail condition \eqref{introduction-regular-variation}, the following convergence holds 
\begin{equation}\label{stable-limit-conclusion}
\frac{S_n-vn}{a_n}\xrightarrow[n\to\infty]{(d)}\mathcal{S}_\alpha(1)
\end{equation}
where $a_n$ satisfies \eqref{introduction:stable-normalization} and $\mathcal{S}_\alpha$ is defined by \eqref{introduction:stable-process-characteristic-function}.
\end{theorem}

When $\alpha\in(0,1)$, the cycle reward has infinite mean, so we study the position without centering. The same normalization gives the following limit.

\begin{theorem}\label{thm:stable-subordinator-limit}
Assume the tail condition \eqref{introduction-regular-variation}, now with $\alpha\in(0,1)$. Let $a_n$ satisfy \eqref{introduction:stable-normalization}. Then
\begin{equation*}
\frac{S_n}{a_n}\xrightarrow[n\to\infty]{(d)}\mathcal{S}'_\alpha(1)
\end{equation*}
where $\mathcal{S}'_\alpha$ is the $\alpha$-stable subordinator with zero drift and L\'evy measure $\alpha x^{-\alpha-1}\mathbf{1}_{(0,\infty)}(x)\,\mathrm{d}x$.
\end{theorem}

To prove these two results, we use the Markov chain $(G_n,\Delta M_n)$, where $\Delta M_n=M_n-M_{n-1}$ is the increase of the running maximum at each step. After checking the assumptions of \cite[Theorem 3.3 and Theorem 3.4]{CattiauxManouAbi2014}, we obtain the corresponding stable limits for the running maximum. Since $S_n=M_n-G_n$ and $G_n/a_n\to0$ in probability, these limits also hold for the position of the walker.

The paper is organized as follows. Section \ref{sec:gap-regenerative-structure} studies the gap chain, derives its transition kernel, and proves that it has a unique invariant distribution to which it converges geometrically in total variation. Section \ref{subsec:cycle-moments-velocity} divides the path at successive relocation times into independent cycles, and uses this regenerative structure to obtain the long-term speed of the running maximum process. Section \ref{sec:laws-large-numbers} proves the weak and strong laws of large numbers for the random walk position and identifies their necessary and sufficient moment conditions. Section \ref{sec:central-limit-theorem} establishes the corresponding central limit theorem under second-moment assumptions. Finally, Section \ref{sec:stable-fluctuations} proves the stable limit theorems for $\alpha\in(1,2)$ and $\alpha\in(0,1)$.

\section{Preliminaries on the gap chain}
\label{sec:gap-regenerative-structure}

Recall that $(B_n)_{n\geq1}$ is a sequence of i.i.d. Bernoulli random variables with parameter $p$, independent of $(X_n)_{n\geq1}$ and $(R_n)_{n\geq1}$. The variable $B_{n+1}$ determines the move of the random walk from time $n$ to time $n+1$. If $B_{n+1}=1$, the walker takes the ordinary random-walk step $X_{n+1}$, so that $S_{n+1}=S_n+X_{n+1}$. If $B_{n+1}=0$, a relocation occurs and $S_{n+1}=M_n-R_{n+1}$, where $M_n:=\max_{0\leq k\leq n}S_k$.

To keep track of the position of the walk relative to its running maximum, recall that the gap at time $n\geq 0$ is defined by
\begin{equation*}
G_n:=M_n-S_n
\end{equation*}
In particular, $G_n\geq 0$. We also denote increase of the running maximum produced by the $n$-th step by
\begin{equation*}
\Delta M_n:=M_n-M_{n-1},\quad n\geq 1
\end{equation*}
From the definition of the random walk $(S_n)_{n\geq 0}$ in \eqref{introduction-model}, we obtain
\begin{equation*}
\label{eq:gap-recursion}
G_{n+1}=
\begin{cases}
(G_n-X_{n+1})^+, & B_{n+1}=1\\[1mm]
R_{n+1}^+,       & B_{n+1}=0
\end{cases}
\end{equation*}
and
\begin{equation*}
\label{eq:maximum-increment}
\Delta M_{n+1}=
\begin{cases}
(X_{n+1}-G_n)^+, & B_{n+1}=1\\[1mm]
R_{n+1}^-,       & B_{n+1}=0
\end{cases}
\end{equation*}
Thus, during an ordinary step, the running maximum increases only when the current step $X_{n+1}$ is larger than the previous gap $G_n$. During a relocation, the new gap is given by $R_{n+1}^+$, whereas $R_{n+1}^-$ gives the amount by which the relocation increases the running maximum.

The first identity also shows that $(G_n)_{n\geq 0}$ is a Markov chain on $\mathbb{N}_0$, since for every $n\geq 0$, given $G_n$, the next gap is determined by the fresh and independent random variables $B_{n+1}$, $X_{n+1}$, and $R_{n+1}$.

Define $Q$ to be the one-step Markov transition kernel for $G$ during the ordinary random-walk steps
\begin{equation*}
Q(g,A):=\mathbb{P}\left((g-X)^+\in A\right),\quad g\in\mathbb{N}_0,\quad A\subseteq\mathbb{N}_0
\end{equation*}
Since an ordinary step occurs with probability $p$, while a relocation occurs with probability $1-p$, the transition kernel of the gap chain $(G_n)_{n\geq 0}$ is
\begin{align}\label{eq:gap-transition-kernel}
P_G(g,A):=\mathbb{P}\left(G_{n+1}\in A\mid G_n=g\right)=pQ(g,A)+(1-p)\psi(A)
\end{align}
where $\psi$ denotes the law of $R^+$. The second term comes from the resetting rule.

Throughout this work, for any probability measure $\eta$ on $\mathbb{N}_0$, we denote by $\eta Q$ the distribution obtained by applying one $Q$-transition to an initial state with distribution $\eta$. Explicitly
\begin{equation*}
(\eta Q)(A):=\sum_{g\in\mathbb{N}_0}\eta({g})Q(g,A)
\end{equation*}

The reset representation in \eqref{eq:gap-transition-kernel} makes it possible to identify the invariant law of $(G_n)_{n\geq 0}$ explicitly. After a relocation, the gap $R^+$ has law $\psi$, and if this is followed by $k$ ordinary steps, its law becomes $\psi Q^k$. The following proposition is a consequence of \cite[Proposition 1 and Corollary 1]{AvrachenkovPiunovskiyZhang2018} for Markov chains with independent resetting.

\begin{proposition}\label{prop:gap-invariant-law}
The gap chain $(G_n)_{n\geq 0}$ has the unique invariant probability measure
\begin{equation}\label{eq:gap-invariant-law}
\pi:=(1-p)\sum_{k=0}^{\infty}p^k\psi Q^k
\end{equation}
Moreover, the chain is uniformly geometrically ergodic. Namely, for any two probability measures $\eta_1$ and $\eta_2$ on $\mathbb{N}_0$
\begin{equation}\label{eq:gap-tv-contraction}
\left\|\eta_1 P_G^n-\eta_2 P_G^n\right\|_{\mathrm{TV}}\leq p^n\left\|\eta_1-\eta_2\right\|_{\mathrm{TV}},\quad n\geq 0
\end{equation}
\end{proposition}
In particular, by \eqref{eq:gap-tv-contraction}, the law of $G_n$ converges to the probability measure $\pi$ in total variation. It follows that $(G_n)_{n\geq0}$ is tight.

\begin{proof}
It is immediate to see the measure in \eqref{eq:gap-invariant-law} is a probability measure. Using \eqref{eq:gap-transition-kernel}, we obtain
\begin{align*}
\pi P_G= (1-p)\sum_{k=1}^{\infty}p^k\psi Q^k+(1-p)\psi =\pi
\end{align*}
Thus, $\pi$ is invariant.

The reset term in \eqref{eq:gap-transition-kernel} does not depend on the current state. Consequently,
\begin{equation*}
\eta_1P_G-\eta_2P_G =p(\eta_1Q-\eta_2Q)
\end{equation*}
Since every Markov kernel is a contraction in total variation,
\begin{equation*}
\left\|\eta_1P_G-\eta_2P_G\right\|_{\mathrm{TV}}\leq p\left\|\eta_1-\eta_2\right\|_{\mathrm{TV}}
\end{equation*}
Iterating this inequality proves \eqref{eq:gap-tv-contraction}. Consequently, the distance between the laws of two copies of the gap chain decreases geometrically. If both $\eta_1$ and $\eta_2$ are invariant, the left-hand side of \eqref{eq:gap-tv-contraction} is independent of $n$, whereas its right-hand side tends to zero as $n\to\infty$. Hence, the invariant probability measure for $(G_n)_{n\geq 0}$ is unique. Taking $\eta_2=\pi$ also shows that, uniformly over the initial law, the distribution of $G_n$ converges to $\pi$ at rate $p^n$.
\end{proof}

\section{The renewal structure of the cycles}
\label{subsec:cycle-moments-velocity}

Following the decomposition at reset times in \cite[Section 3.1]{CanDoanNguyen2021}, we divide the path into cycles at successive relocation times. This regenerative decomposition will allow us to derive limit theorems for the running maximum from classical results for i.i.d random variables. For background on regenerative processes, see \cite[Chapter VI]{Asmussen2003}. Define the successive relocation times by
\begin{align}
\label{eq:relocation-times}
T_1:=\inf\{n\geq 1:B_n=0\},\quad T_{k+1}:=\inf\{n>T_k:B_n=0\},\quad k\geq 1
\end{align}
Since $p\in (0,1)$, all these times are finite almost surely. For $k\geq 1$, set
\begin{equation}
\label{eq:cycle-length-reward}
L_k:=T_{k+1}-T_k,\quad Z_k:=M_{T_{k+1}-1}-M_{T_k-1}
\end{equation}
Thus, the $k$-th cycle begins with the relocation at time $T_k$ and ends immediately before the relocation at time $T_{k+1}$. Its length is $L_k$, and its reward $Z_k$ is the total increase of the running maximum during the cycle.

The initial relocation increases the maximum by $R_{T_k}^-$ and leaves a gap of $R_{T_k}^+$. The subsequent ordinary steps increase the maximum only to the extent that their largest cumulative displacement exceeds this gap. Thus,
\begin{equation*}
    Z_k=R_{T_k}^-+\left(\max_{0\leq j\leq L_k-1}\sum_{i=1}^{j}X_{T_k+i}-R_{T_k}^+\right)^+
\end{equation*}

To describe the common law of these cycles without carrying the random time indices, let $J$ be independent of $R,X_1,X_2,\ldots$, with
\begin{equation*}
    \mathbb{P}(J=j)=(1-p)p^j,\quad j\in\mathbb{N}_0
\end{equation*}
It counts the ordinary steps following the initial relocation. Write
\begin{equation*}
    \widehat{S}_0:=0,\quad
    \widehat{S}_j:=\sum_{i=1}^{j}X_i,\quad
    \widehat{M}_j:=\max_{0\leq i\leq j}\widehat{S}_i
\end{equation*}
Relative to the maximum immediately before the initial relocation, the position after $j$ ordinary steps is $-R+\widehat{S}_j$. The length and reward of such generic cycle are therefore
\begin{equation}
\label{eq:generic-cycle-reward}
    L:=J+1,\quad Z:=(\widehat{M}_J-R)^+
\end{equation}
Equivalently,
\begin{equation*}
    Z=R^-+(\widehat{M}_J-R^+)^+
\end{equation*}
Here $R^-$ is the increase caused by the initial relocation, and $(\widehat{M}_J-R^+)^+$ is the subsequent increase produced by the ordinary steps. This representation holds for either sign of $R$.

\begin{lemma}\label{lem:cycle-law}
The sequence
\begin{equation*}
\left(L_k,Z_k\right)_{k\geq1}
\end{equation*}
is i.i.d, with common law equal to that of $(L,Z)$ defined in \eqref{eq:generic-cycle-reward}. In particular,
\begin{equation}
\label{eq:cycle-length-law}
\mathbb{P}(L=\ell)=(1-p)p^{\ell-1}, \quad \ell\geq 1
\end{equation}
\end{lemma}

\begin{proof}
At time $T_k$, the relocation places the walker at $M_{T_k-1}-R_{T_k}$. It is followed by $L_k-1$ ordinary steps, where $L_k-1$ has the geometric distribution with parameter $1-p$ on $\mathbb{N}_0$. The increases of the maximum within this cycle are
\begin{equation*}
    \Delta M_{T_k}=R_{T_k}^-,
    \quad
    \Delta M_{T_k+j}=\left(X_{T_k+j}-G_{T_k+j-1}\right)^+,
    \quad 1\leq j\leq L_k-1
\end{equation*}
Thus, the cycle reward is
\begin{equation*}
    Z_k=R_{T_k}^-+\sum_{j=1}^{L_k-1}\left(X_{T_k+j}-G_{T_k+j-1}\right)^+
    =\left(
        \max_{0\leq j\leq L_k-1}
        \sum_{i=1}^{j}X_{T_k+i}-R_{T_k}
    \right)^+
\end{equation*}
This has the same form as \eqref{eq:generic-cycle-reward}. To identify the distribution, fix $j\geq0$. Conditional on $L_k=j+1$, the variables
\begin{equation*}
    (R_{T_k},X_{T_k+1},\ldots,X_{T_k+j})
\end{equation*}
have the same joint law as $(R, X_1,\ldots, X_j)$, since the relocation times $T_k$'s and cycle lengths $L_k$'s depend only on the sequence $B_n$'s, which is independent of the step $X$ and relocation variable $R$. Consequently,
\begin{equation*}
    Z_k\mid (L_k=j+1) \overset{(d)}{=} (\widehat{M}_j-R)^+
\end{equation*}
Combining this conditional distribution with $\mathbb{P}(L_k=j+1)=\mathbb{P}(J=j)=(1-p)p^j$ shows that $(L_k,Z_k)$ has the same joint law as $(L,Z)$. 

We next show the independence. Each pair $(L_k,Z_k)$ is determined by the block
\begin{equation*}
    \left(L_k,\ R_{T_k},\ (X_{T_k+j})_{1\leq j\leq L_k-1}\right)
\end{equation*}
Conditional on $(B_n)_{n\geq1}$, these blocks use disjoint collections of independent step and relocation variables, and each block's conditional law depends only on $L_k$. Since the cycle lengths are independent, the blocks are independent. Therefore, so are the pairs $(L_k, Z_k)_{k\geq1}$.
\end{proof}

\begin{remark}
To compute the mean cycle reward, we need to know how high the ordinary walk climbs before the next relocation. Spitzer's identity connects this maximum with the distributions of the ordinary walk at fixed times. More precisely, \cite[Theorem~3.1]{Spitzer1956}, together with $\mathbb{P}(J=j)=(1-p)p^j$, gives
\begin{equation*}
    \mathbb{E}\left(s^{\widehat{M}_J}\right)=\exp\left\{\sum_{j=1}^{\infty}\frac{p^j}{j}\left(\mathbb{E}\left(s^{(\widehat S_j)^+}\right)-1\right)\right\},\quad 0<s\leq1
\end{equation*}
No moment assumptions are needed for this identity. For example, suppose that relocations reset the walker exactly to its running maximum, so that $R=0$ almost surely. Then $Z=\widehat{M}_J$. If $\mathbb{E}(X^+)<\infty$, differentiating at $s=1$ gives
\begin{equation*}
    v=(1-p)\mathbb{E}(Z)=(1-p)\sum_{j=1}^{\infty}\frac{p^j}{j}\mathbb{E}\left((\widehat S_j)^+\right)
\end{equation*}
Thus Spitzer's identity expresses the limiting speed of the walk with relocations directly in terms of the ordinary walk.

For general $R$, we average over the relocation distance. Since $R$ and $\widehat{M}_J$ are independent
\begin{equation*}
    \mathbb{P}(Z\geq k)=\sum_{r\in\mathbb{Z}}\mathbb{P}(R=r)\mathbb{P}(\widehat{M}_J\geq r+k),\quad k\geq1
\end{equation*}
These tail probabilities give the mean reward and, when finite, its second moment. This provides a general route to computing the cycle rewards used in our limit theorems. In Section \ref{sec:geometric-right-continuous}, the geometric law of $\widehat{M}_J$ for upward skip-free steps makes these calculations explicit. 
\end{remark}

The limit theorems below require moment conditions on the cycle reward $Z$. The next lemma translates these conditions into assumptions on the original variables $X$ and $R$ of the random walk. We note only a large ordinary random-walk step with $X>0$ or a relocation with $R<0$ can increase the running maximum. Consequently, the relevant one-sided variables are $X^+$ and $R^-$.

\begin{lemma}\label{lem:cycle-reward-moments}
For $r\in\{1,2\}$, we have
\begin{equation}
\label{eq:cycle-moment-equivalence}
\mathbb{E}(Z^r)<\infty \quad\text{if and only if}\quad \mathbb{E}((X^+)^r)<\infty \quad\text{and}\quad \mathbb{E}((R^-)^r)<\infty
\end{equation}
\end{lemma}

\begin{proof}
Since
\begin{equation*}
    \widehat{M}_J\leq\sum_{j=1}^{J}X_j^+
\end{equation*}
the representation \eqref{eq:generic-cycle-reward} gives
\begin{equation}\label{eq:cycle-reward-upper-bound}
    0\leq Z=R^-+(\widehat{M}_J-R^+)^+\leq R^-+\sum_{j=1}^{J}X_j^+
    \quad\text{a.s.}
\end{equation}
Suppose first that $\mathbb{E}((X^+)^r)<\infty$ and $\mathbb{E}((R^-)^r)<\infty$. For $r=1$, the independence of $J$ and $(X_j)_{j\geq1}$ give
\begin{equation*}
\mathbb{E}\left(\sum_{j=1}^{J}X_j^+\right)=\mathbb{E}(J)\,\mathbb{E}(X^+)=\frac{p}{1-p}\,\mathbb{E}(X^+)
\end{equation*}
Thus, \eqref{eq:cycle-reward-upper-bound} implies that $Z\in L^1$. For $r=2$, conditioning on $J$ gives
\begin{align*}
\mathbb{E} \left(\left(\sum_{j=1}^{J}X_j^+\right)^2\right)=\mathbb{E}(J)\,\mathbb{E}\left((X^+)^2\right)+\mathbb{E}(J(J-1))\left(\mathbb{E}(X^+)\right)^2
\end{align*}
The right-hand side is finite whenever $X^+\in L^2$, because $J$ is a $\text{Geom}(1-p)$-distributed random variable on $\mathbb{N}_0$ and has moments of every order. Moreover,
\begin{equation*}
Z^2 \leq 2(R^-)^2+2\left(\sum_{j=1}^{J}X_j^+\right)^2 \quad \text{ a.s}
\end{equation*}
This proves the sufficient direction of
\eqref{eq:cycle-moment-equivalence}.

Conversely, suppose that $\mathbb{E}(Z^r)<\infty$. Since the relocation at the beginning of a cycle contributes $R^-$ to its reward
\begin{equation*}
Z\geq R^- \quad \text{ a.s}
\end{equation*}
It follows that $\mathbb{E}((R^-)^r)<\infty$. Since $R^+$ is finite almost surely, there is a $K\in\mathbb{N}_0$ such that
\begin{equation*}
\mathbb{P}(R^+\leq K)>0
\end{equation*}
On the event $\{J\geq1,R^+\leq K\}$, the first ordinary step increases the maximum by $(X_1-R^+)^+$, which is at least $(X_1-K)^+$. Since $Z$ includes this increase, we obtain
\begin{equation*}
Z\geq (X_1-R^+)^+\mathbbm{1}_{\{J\geq1,R^{+}\leq K\}}\geq (X_1-K)^+\mathbbm{1}_{\{J\geq1,R^{+}\leq K\}} \quad \text{ a.s}
\end{equation*}
Consequently, for $r\in\{1,2\}$, independence implies
\begin{align*}
\mathbb{E}(Z^r)\geq\mathbb{E}\left(\mathbbm{1}_{\{J\geq1,\,R^+\leq K\}}\left((X_1-K)^+\right)^r\right)=p\,\mathbb{P}(R^+\leq K)\mathbb{E}\left(((X-K)^+)^r\right)
\end{align*}
Therefore, together with the assumption, it gives $\mathbb{E}((X^+)^r)<\infty$. We complete the proof of \eqref{eq:cycle-moment-equivalence}.
\end{proof}

In the following, we assume
\begin{equation}
\label{eq:weak-moment-assumptions}
\mathbb{E}(X^+)<\infty,\quad \mathbb{E}(R^-)<\infty
\end{equation}
By Lemma \ref{lem:cycle-reward-moments}, \eqref{eq:weak-moment-assumptions} is equivalent to assuming $\mathbb{E}(Z)<\infty$.

\section{Proof of Theorem \ref{thm:strong-lln}}
\label{sec:laws-large-numbers}

To transfer the cycle-by-cycle description back to the original time parameter, we first record the asymptotic frequency of relocations. Define
\begin{equation}
\label{eq:relocation-count}
\mathcal{N}(n):=\sum_{k=1}^{n}\mathbbm{1}_{\{B_k=0\}}
\end{equation}
to be the number of relocations by time $n$. The strong law of large numbers gives
\begin{equation}
\label{eq:relocation-count-slln}
\frac{\mathcal{N}(n)}{n}\xrightarrow[n\to\infty]{a.s.} 1-p
\end{equation}

\begin{proposition}\label{prop:maximum-lln}
If $\mathbb{E}(X^+)<\infty\text{ and } \mathbb{E}(R^-)<\infty$, then
\begin{equation}\label{eq:maximum-finite-mean-lln}
\frac{M_n}{n} \xrightarrow[n\to\infty]{a.s.}v
\end{equation}
If $\mathbb{E}(X^+)=\infty\text{ or } \mathbb{E}(R^-)=\infty$, then
\begin{equation}\label{eq:maximum-infinite-mean-lln}
\frac{M_n}{n}\xrightarrow[n\to\infty]{a.s.}+\infty
\end{equation}
\end{proposition}

\begin{proof}
Recall $T_k$ is the time at which the relocation occurs for the $k$-th time. For $n\geq T_1$, and we observe
\begin{equation*}
T_{\mathcal{N}(n)}\leq n<T_{\mathcal{N}(n)+1}
\end{equation*}
The first $\mathcal{N}(n)-1$ cycles have been completed, whereas the $\mathcal{N}(n)$-th cycle is only partially observed. Since $(M_n)_{n\geq 0}$ is nondecreasing, the contribution of this incomplete cycle lies between zero and its full cycle reward $Z_{\mathcal{N}(n)}$. Therefore, by \eqref{eq:cycle-length-reward}
\begin{equation}
\label{eq:maximum-cycle-sandwich}
\sum_{k=1}^{\mathcal{N}(n)-1}Z_k\leq M_n-M_{T_1-1} \leq \sum_{k=1}^{\mathcal{N}(n)}Z_k
\end{equation}
The initial term $M_{T_1-1}$ is finite almost surely. By the condition on $X^+$ and $R^-$, we have $\mathbb{E}(Z)<\infty$. And the strong LLN together with \eqref{eq:relocation-count-slln} and \eqref{eq:maximum-cycle-sandwich} proves $M_n/n\to (1-p)\mathbb{E}(Z)$ a.s. And \eqref{eq:maximum-finite-mean-lln} is given by \eqref{eq:velocity-cycle-definition}. The finite initial segment before $T_1$ has no effect on the limit.

If either $\mathbb{E}(X^+)=\infty$ or $\mathbb{E}(R^-)=\infty$, we have $\mathbb{E}(Z)=\infty$. Then, for every positive integer $\ell$, the strong LLN applied to the truncated variables $Z_k\wedge \ell$ yields
\begin{equation*}
\liminf_{m\to\infty}\frac{1}{m}\sum_{k=1}^{m}Z_k \geq \liminf_{m\to\infty}\frac{1}{m}\sum_{k=1}^{m}(Z_k\wedge \ell)\geq\mathbb{E}(Z\wedge \ell)\quad\text{a.s.}
\end{equation*}
These inequalities hold for every $\ell\in\mathbb{N}$ almost surely. Letting $\ell\uparrow\infty$ and applying the monotone convergence theorem, we obtain
\begin{equation}\label{divergence of sum of Z_n}
\liminf_{m\to\infty}\frac{1}{m}\sum_{k=1}^{m}Z_k=\infty \quad\text{a.s.}
\end{equation}
and since
\begin{align}\label{lower bound of the all complete cycle rewards}
\frac{M_n-M_{T_1-1}}{n}\geq\frac{\mathcal{N}(n)-1}{n}\frac{1}{\mathcal{N}(n)-1}\sum_{k=1}^{\mathcal{N}(n)-1}Z_k
\end{align}
By \eqref{divergence of sum of Z_n}, \eqref{lower bound of the all complete cycle rewards} and the finiteness of $M_{T_1-1}$, \eqref{eq:maximum-infinite-mean-lln} follows.
\end{proof}

The preceding proposition determines the growth of the running maximum. Since $S_n=M_n-G_n$, it remains to control the gap.

\begin{lemma}\label{lem:gap-negligibility}
Let $(a_n)_{n\geq 0}$ be any deterministic sequence such that $a_n\to\infty$. Then
\begin{equation}\label{eq:gap-general-probability-negligibility}
\frac{G_n}{a_n}\xrightarrow[n\to\infty]{(\mathbb{P})}0
\end{equation}
If we also have
\begin{equation}
\label{eq:negative-gap-moments}
\mathbb{E}(R^+)<\infty,\quad \mathbb{E}(X^-)<\infty
\end{equation}
then
\begin{equation*}
\frac{G_n}{n}\xrightarrow[n\to\infty]{a.s.}0
\end{equation*}
\end{lemma}

\begin{proof}
By Proposition \ref{prop:gap-invariant-law}, the law of $G_n$ converges to $\pi$ in total variation. Hence, $(G_n)_{n\geq0}$ is tight, and this gives us \eqref{eq:gap-general-probability-negligibility}. For the almost sure assertion, recall $L_k:=T_{k+1}-T_k$, the length of the $k$-th cycle, and define 
\begin{equation*}
Y_k:=R_{T_k}^++\sum_{j=1}^{L_k-1}X_{T_k+j}^-
\end{equation*}
by the independence between cycles, $(Y_k)_{k\geq 1}$ are i.i.d, and by assumption \eqref{eq:negative-gap-moments}
\begin{equation*}
\mathbb{E}(Y_1)=\mathbb{E}(R^+)+\frac{p}{1-p}\mathbb{E}(X^-)<\infty
\end{equation*}
Thus, for every $\varepsilon>0$
\begin{equation*}
\sum_{k=1}^{\infty}\mathbb{P}(Y_k>\varepsilon k)=\sum_{k=1}^{\infty}\mathbb{P}(Y_1>\varepsilon k)<\frac{\mathbb{E}(Y_1)}{\epsilon}<\infty
\end{equation*}
By the first Borel--Cantelli lemma, we get
\begin{equation}
\label{eq:cycle-envelope-sublinear}
\frac{Y_k}{k}\xrightarrow[k\to\infty]{a.s.} 0
\end{equation}
Since $T_{\mathcal{N}(n)}\leq n<T_{\mathcal{N}(n)+1}$, $G_{n}\leq Y_{\mathcal{N}(n)}$. In particular, $\mathcal{N}(n)\to\infty$ almost surely. Therefore, by \eqref{eq:relocation-count-slln} and \eqref{eq:cycle-envelope-sublinear} 
\begin{equation*}
0\leq\frac{G_n}{n}\leq\frac{Y_{\mathcal{N}(n)}}{\mathcal{N}(n)}\frac{\mathcal{N}(n)}{n}
\xrightarrow[n\to\infty]{a.s.}0
\end{equation*}
we complete the proof.
\end{proof}

Combining the growth of the maximum with the negligibility of the gap now gives the weak law of large numbers for the original walk $(S_n)_{n\geq 0}$.

\begin{theorem}[Weak law of large numbers]
\label{thm:weak-lln}
We have the following convergence to a finite limit
\begin{equation}
\label{eq:weak-lln-finite-limit}
\frac{S_n}{n}\xrightarrow[n\to\infty]{(\mathbb{P})} v
\end{equation}
if and only if
\begin{equation}\label{eq:weak-lln-iff-moments}
\mathbb{E}(X^+)<\infty,\quad\mathbb{E}(R^-)<\infty
\end{equation}
where $v$ is given by \eqref{eq:velocity-cycle-definition}. If either moment in
\eqref{eq:weak-lln-iff-moments} is infinite, then
\begin{equation}
\label{eq:weak-lln-infinite-limit}
\frac{S_n}{n}\xrightarrow[n\to\infty]{(\mathbb{P})}+\infty
\end{equation}
\end{theorem}

\begin{proof}
Under \eqref{eq:weak-lln-iff-moments}, Lemma \ref{lem:cycle-reward-moments} gives $\mathbb{E}(Z)<\infty$. Proposition \ref{prop:maximum-lln} and Lemma \ref{lem:gap-negligibility}, with $a_n=n$, yield
\begin{equation*}
\frac{S_n}{n}=\frac{M_n}{n}-\frac{G_n}{n}\xrightarrow[n\to\infty]{(\mathbb{P})}v
\end{equation*}

If either moment in \eqref{eq:weak-lln-iff-moments} is infinite, Lemma \ref{lem:cycle-reward-moments} gives $\mathbb{E}(Z)=\infty$, and hence Proposition \ref{prop:maximum-lln} gives $M_n/n\to+\infty$ a.s. At the same time, $G_n/n\to 0$ in probability by Lemma
\ref{lem:gap-negligibility}. Thus, for every $K<\infty$
\begin{align*}
\mathbb{P}\left(\frac{S_n}{n}\leq K\right)\leq\mathbb{P}\left(\frac{M_n}{n}\leq K+1\right)+\mathbb{P}\left(\frac{G_n}{n}>1\right)\longrightarrow 0
\end{align*}
This proves \eqref{eq:weak-lln-infinite-limit} and, consequently, the necessity of \eqref{eq:weak-lln-iff-moments} for convergence to a finite constant.
\end{proof}

The weak law requires only the integrability of $X^+$ and $R^-$, which govern increases of the running maximum. The strong law convergence also requires control of $X^-$ and $R^+$, since these terms can produce large gaps below the maximum. This leads to the following sharp criterion.

\begin{proof}[Proof of Theorem \ref{thm:strong-lln}]
Suppose first that \eqref{eq:strong-lln-iff-moments} holds. Proposition \ref{prop:maximum-lln} gives
\begin{equation*}
\frac{M_n}{n}\xrightarrow[n\to\infty]{a.s.}v
\end{equation*}
whereas the second part of Lemma \ref{lem:gap-negligibility} gives
\begin{equation*}
\frac{G_n}{n}\xrightarrow[n\to\infty]{a.s.}0
\end{equation*}
The identity $S_n=M_n-G_n$ proves the sufficient direction.

Conversely, suppose that \eqref{eq:strong-lln-finite-limit} holds. Theorem \ref{thm:weak-lln} gives
\begin{equation*}
\mathbb{E}(X^+)<\infty,\quad\mathbb{E}(R^-)<\infty
\end{equation*}
Proposition \ref{prop:maximum-lln} therefore yields $M_n/n\to v$ a.s., and hence
\begin{equation}
\label{eq:gap-as-necessary-consequence}
\frac{G_n}{n}=\frac{M_n}{n}-\frac{S_n}{n}\xrightarrow[n\to\infty]{a.s.}0
\end{equation}
It remains to show that \eqref{eq:gap-as-necessary-consequence} forces the remaining moment conditions, $\mathbb{E}(R^+)<\infty$ and $\mathbb{E}(X^-)<\infty$. Suppose first that $\mathbb{E}(R^+)=\infty$. For every positive integer $a$, we have
\begin{equation*}
\sum_{n=1}^{\infty}\mathbb{P}(R^+>an)=\infty
\end{equation*}
The events
\begin{equation*}
\{B_n=0,\ R_n^+>an\},\quad n\geq 1
\end{equation*}
are independent and the sum of their probabilities is infinite. For each fixed $a\in\mathbb{N}$, the second Borel--Cantelli lemma gives
\begin{equation*}
\{B_n=0,\ R_n^+>an\}\quad\text{occurs infinitely often a.s.}
\end{equation*}
Whenever this event occurs, the $n$-th step is a relocation and hence $G_n=R_n^+>an$. Therefore
\begin{equation*}
\limsup_{n\to\infty}\frac{G_n}{n}=+\infty \quad\text{a.s.}
\end{equation*}
contradicting \eqref{eq:gap-as-necessary-consequence}. Thus, $\mathbb{E}(R^+)<\infty$.

If $\mathbb{E}(X^-)=\infty$, the same argument applied to the independent events
\begin{equation*}
\{B_n=1,\ X_n^->an\}
\end{equation*}
shows that they occur infinitely often almost surely for every positive integer $a$. On such an event, \eqref{eq:gap-recursion} gives
\begin{equation*}
G_n=(G_{n-1}-X_n)^+=G_{n-1}+X_n^->an
\end{equation*}
This again contradicts \eqref{eq:gap-as-necessary-consequence}. We conclude that $\mathbb{E}(X^-)<\infty$, completing the proof of \eqref{eq:strong-lln-iff-moments}.
\end{proof}

\section{Proof of Theorem \ref{thm:central-limit-theorem}}
\label{sec:central-limit-theorem}

As in \cite[Section 2.2]{CanDoanNguyen2021}, we divide the path into independent cycles and use their lengths and the increase of the maximum during each cycle to prove the central limit theorem. Here, cycles begin at successive relocation times, whereas their cycles begin at successive visits of the gap to zero. 

We first establish a central limit theorem for the centered rewards of the completed cycles. We then show that the contributions before the first relocation and from the current incomplete cycle vanish after division by $\sqrt{n}$.

Define the centered rewards of the $k$-th completed cycle to be
\begin{align*}
W_k:=Z_k-vL_k, \quad k\geq 1
\end{align*}
and let $K(n)$ denote the number of completed cycles by time $n$. Each such cycle is delimited by two successive relocation times. Hence, we write
\begin{align*}
K(n):=\left(\mathcal{N}(n)-1\right)^+
\end{align*}

We begin with studying the total contribution to the fluctuations from those completed cycles. Recall $\sigma^2:=\operatorname{Var}(Z-vL)$
\begin{lemma}\label{lem:completed-cycle-clt}
Assume that
\begin{equation*}
\mathbb{E}((X^+)^2)<\infty,\quad\mathbb{E}((R^-)^2)<\infty
\end{equation*}
then we have
\begin{equation}
\label{eq:completed-cycle-clt}
\frac{1}{\sqrt{n}}\sum_{k=1}^{K(n)}W_k\xrightarrow[n\to\infty]{(d)}\mathcal{N}\left(0,(1-p)\sigma^2\right)
\end{equation}
\end{lemma}

\begin{proof}
By Lemma \ref{lem:cycle-law} and Lemma \ref{lem:cycle-reward-moments}, and the finite second moment of the geometric cycle length $L$, the variables $(W_k)_{k\geq1}$ are i.i.d. and square-integrable, with
\begin{equation*}
    \mathbb{E}(W_1)=\mathbb{E}(Z)-v\mathbb{E}(L)=0,
    \quad \operatorname{Var}(W_1)=\sigma^2
\end{equation*}
Moreover, \eqref{eq:relocation-count-slln} gives
\begin{equation}
\label{eq:completed-cycle-count}
    \frac{K(n)}{n}\xrightarrow[n\to\infty]{\mathrm{a.s.}}1-p
\end{equation}
Set $m_n:=\lfloor{(1-p)n}\rfloor$, which implies $K(n)/m_n\to1$ almost surely. The central limit theorem in \cite[Proposition 14.1]{BhattacharyaWaymire2022}, applied to $W$ and $K(n)$, together with $K(n)/m_n\to1$ almost surely, yields
\begin{equation*}
    \frac{1}{\sqrt{m_n}}\sum_{k=1}^{K(n)}W_k
    \xrightarrow[n\to\infty]{(d)}\mathcal{N}(0,\sigma^2).
\end{equation*}
Multiplying by $\sqrt{m_n/n}\to\sqrt{1-p}$ and applying Slutsky's theorem proves \eqref{eq:completed-cycle-clt}.
\end{proof}

In the next lemma, we deal with the contribution of the incomplete cycle.

\begin{lemma}\label{lem:completed-cycle-approximation}
Assume that
\begin{equation*}
\mathbb{E}((X^+)^2)<\infty,\quad\mathbb{E}((R^-)^2)<\infty
\end{equation*}
then we have
\begin{equation}
\label{eq:maximum-completed-cycle-approximation}
\frac{1}{\sqrt{n}}\left(M_n-vn-\sum_{k=1}^{K(n)}W_k\right)\xrightarrow[n\to\infty]{(\mathbb{P})}0
\end{equation}
\end{lemma}

\begin{proof}
Define the time of the most recent relocation before time $n$ by
\begin{equation*}
\tau_n:=\max\left(\{k\leq n:B_k=0\}\cup\{0\}\right)
\end{equation*}
and define the age of the current cycle by
\begin{equation*}
A_n:=n-\tau_n
\end{equation*}
Thus, $A_n$ is the number of ordinary steps elapsed since the most recent relocation, with the convention $A_n=n$ if no relocation has occurred by time $n$. For every $\ell\geq 0$ and $n>\ell$
\begin{equation*}
\mathbb{P}(A_n>\ell)=p^{\ell+1}
\end{equation*}
Recall $\mathcal{N}(n)$ is the number of relocations by time $n$. On $\{\mathcal{N}(n)\geq1\}$, let
\begin{equation*}
D_n:=\sum_{j=\tau_n}^{n}\Delta M_j
\end{equation*}
be the increase of the maximum during the current incomplete cycle. Set $D_n:=0$ if no relocation has occurred by time $n$, which has probability $p^n$.

On $\{\mathcal{N}(n)\geq1\}$, the path consists of the part before the first relocation time $T_1$, followed by $K(n)$ completed cycles and the current incomplete cycle. Therefore
\begin{align}
M_n=M_{T_1-1}+\sum_{k=1}^{K(n)}Z_k+D_n\notag \; \text{ and }\;
n=(T_1-1)+\sum_{k=1}^{K(n)}L_k+(A_n+1)
\end{align}
The term $A_n+1$ includes the relocation at time $\tau_n$ and the $A_n$ ordinary steps that follow it. Combining the two identities gives
\begin{align}
M_n-vn-\sum_{k=1}^{K(n)}W_k=M_{T_1-1}-v(T_1-1)+D_n-v(A_n+1)
\label{eq:centered-maximum-decomposition}
\end{align}
On $\{A_n=\ell\}$, with $0\leq\ell\leq n-1$, the current cycle begins with a relocation and is followed by $\ell$ ordinary steps. Hence
\begin{equation}\label{upper-bound-for-D_n}
0\leq D_n\mathbbm{1}_{\{A_n=\ell\}}\leq \left(R_{\tau_n}^-+\sum_{j=1}^{\ell}X_{\tau_n+j}^+\right)\mathbbm{1}_{\{A_n=\ell\}}
\end{equation}
Since $\mathbb{P}(A_n=\ell)=(1-p)p^\ell$ for $0\leq\ell\leq n-1$, \eqref{upper-bound-for-D_n} and independence give
\begin{align*}
\sup_{n\geq1}\mathbb{E}(D_n)
\leq\sum_{\ell=0}^{\infty}(1-p)p^\ell
\left(\mathbb{E}(R^-)+\ell\mathbb{E}(X^+)\right)=\mathbb{E}(R^-)+\frac{p}{1-p}\mathbb{E}(X^+)<\infty
\end{align*}
Markov's inequality therefore yields
\begin{equation}\label{incomplete-reward-negligible}
\frac{D_n}{\sqrt n}\xrightarrow[n\to\infty]{(\mathbb{P})}0
\end{equation}
The geometric tail of $A_n$ also gives, for every $\varepsilon>0$
\begin{equation}\label{A_n negligible}
\mathbb{P}\left(A_n>\varepsilon\sqrt{n}\right)\leq p^{\lfloor\varepsilon\sqrt{n}\rfloor+1}\longrightarrow 0
\end{equation}
Therefore, $A_n/ \sqrt{n}\to 0$ in probability. Finally, $T_1<\infty$ almost surely, so
\begin{equation}\label{initial-segment-negligible-over-sqrt{n}}
\frac{M_{T_1-1}-v(T_1-1)}{\sqrt{n}} \xrightarrow[n\to\infty]{a.s.}0
\end{equation}
The decomposition \eqref{eq:centered-maximum-decomposition} fails only when no relocation has occurred by time $n$, an event of probability $p^n$, which tends to $0$ as $n\to\infty$. Combining \eqref{incomplete-reward-negligible} and \eqref{A_n negligible} proves \eqref{eq:maximum-completed-cycle-approximation}.
\end{proof}

\begin{proof}[Proof of Theorem \ref{thm:central-limit-theorem}]
By Lemma \ref{lem:completed-cycle-clt} and Lemma \ref{lem:completed-cycle-approximation}, Slutsky's theorem gives
\begin{equation}
\label{eq:maximum-clt}
\frac{M_n-vn}{\sqrt{n}}\xrightarrow[n\to\infty]{(d)}\mathcal{N}\left(0,(1-p)\sigma^2\right)
\end{equation}
Moreover, Lemma \ref{lem:gap-negligibility}, applied with $a_n=\sqrt{n}$, gives
\begin{equation*}
\frac{G_n}{\sqrt{n}}
\xrightarrow[n\to\infty]{(\mathbb{P})}0
\end{equation*}
Since $S_n=M_n-G_n$,
\begin{equation*}
\frac{S_n-vn}{\sqrt{n}}=\frac{M_n-vn}{\sqrt{n}}-\frac{G_n}{\sqrt{n}}
\end{equation*}
A final application of Slutsky's theorem proves \eqref{eq:clt-conclusion}.
\end{proof}

\begin{remark}
The moment assumptions in Theorem \ref{thm:strong-lln} and Theorem \ref{thm:central-limit-theorem} are different. By Lemma \ref{lem:cycle-reward-moments}, the first and second moments of the cycle reward are determined by the tail of $X^+$ and $R^-$. The strong LLN additionally requires control of the tail of $X^-$ and $R^+$, since these tails determine the size of the gap between the walk and its running maximum. For the central limit theorem, by Lemma \ref{lem:gap-negligibility}, this additional control is unnecessary because the gap is negligible in probability on every diverging scale. Thus, only the square integrability is required for $X^+$ and $R^-$.
\end{remark}

\section{Example: geometric relocations and right-continuous steps}
\label{sec:geometric-right-continuous}

We now apply the preceding limit theorems to an example in which the
cycle moments can be computed explicitly. The calculation combines our
cycle representation with a classical first-passage identity for upward
skip-free random walks.

Fix $p\in(0,1)$, and suppose that the relocation distance is geometric
\begin{equation*}
    \mathbb{P}(R=r)=(1-\rho)\rho^r,\quad r\in\mathbb{N}_0,\quad \rho\in[0,1)
\end{equation*}
and that the ordinary steps are right-continuous, or upward skip-free, namely
\begin{equation*}
    X\in\{\ldots,-2,-1,0,1\}\quad\text{a.s.},
    \; \text{ with }\; \mathbb{P}(X=1)>0
\end{equation*}
Thus, ordinary steps can move at most one unit to the right, whereas leftward jumps may be arbitrarily large. Relocations place the walker at or below its running maximum. The law of $X$ is otherwise arbitrary, and no moment assumption on $X^-$ is imposed.

Since $X^+\leq1$ and $R^-=0$, the assumptions of Theorem \ref{thm:central-limit-theorem} and Theorem \ref{thm:weak-lln} are automatically satisfied. By Lemma \ref{lem:cycle-law}, we can evaluate their constants using the generic cycle $(L,Z)$ from \eqref{eq:generic-cycle-reward}. These constants are
\begin{equation}
\label{eq:geometric-example-constants}
    v=(1-p)\mathbb{E}(Z),\quad \sigma^2=\operatorname{Var}(Z-vL)
\end{equation}
Recall that a cycle consists of its initial relocation followed by $J$
ordinary steps, so
\begin{equation*}
L=J+1,\quad \mathbb{P}(J=j)=(1-p)p^j,\quad j\in\mathbb{N}_0
\end{equation*}
where $J$ is independent of $R,X_1,X_2,\ldots$.

Recall the walk $\widehat{S}_j$ and its running maximum $\widehat{M}_j$ introduced in \eqref{eq:generic-cycle-reward} and 
\begin{equation*}
    Z=(\widehat{M}_J-R)^+
\end{equation*}
Since $R\geq0$ and $X\leq1$ in this example, we have $0\leq Z\leq J$, so all
moments of $Z$ are finite. To find the law of this cycle reward, let
\begin{equation*}
    \widehat\tau_m:=\inf\{j\geq0:\widehat{S}_j=m\},\quad m\geq1
\end{equation*}
The reflected walk $-\widehat{S}$ is left-continuous, so the classical result for the left-continuous random walk in \cite[Chapter IV, Exercise 12]{Spitzer1976} gives
\begin{equation*}
    \mathbb{E}\left(p^{\widehat\tau_m};\,\widehat\tau_m<\infty\right)=
    \zeta^m
\end{equation*}
where $\zeta\in(0,1)$ is the unique solution of
\begin{equation}\label{eq:right-continuous-root-equation}
    \zeta=p\,\mathbb{E}\left(\zeta^{1-X}\right)
\end{equation}
The power $\zeta^m$ follows from the strong Markov property and the walk must cross the levels $1,\ldots,m$ successively.

Since $J$ is independent of the ordinary walk and $\mathbb{P}(J\geq n)=p^n$, we obtain
\begin{align*}
    \mathbb{P}(\widehat{M}_J\geq m)
    &=\mathbb{P}(\widehat\tau_m\leq J)=\sum_{n=0}^{\infty}p^n\mathbb{P}(\widehat\tau_m=n)=\mathbb{E}\left(p^{\widehat\tau_m};\,\widehat\tau_m<\infty\right)=\zeta^m
\end{align*}
Thus $\zeta$ is the probability that the auxiliary ordinary walk started from $0$ reaches level $1$ during a generic cycle. 

Conditioning on the initial relocation distance now gives, for $k\geq1$
\begin{align*}
    \mathbb{P}(Z\geq k)=\sum_{r=0}^{\infty}(1-\rho)\rho^r
      \mathbb{P}(\widehat{M}_J\geq r+k)=\sum_{r=0}^{\infty}(1-\rho)\rho^r\zeta^{r+k}=\frac{1-\rho}{1-\rho\zeta}\,\zeta^k
\end{align*}
Writing $\mu:=\mathbb{E}(Z)$ for the mean reward of the generic cycle, the tail sum formulas give
\begin{align}\label{eq:geometric-cycle-reward-first-two-moments}
\mu=\mathbb{E}(Z)=\sum_{k=1}^{\infty}\mathbb{P}(Z\geq k)=\frac{(1-\rho)\zeta}{(1-\zeta)(1-\rho\zeta)}
\end{align}
and the second moment, which is useful in the computation of the CLT
\begin{align*}
\mathbb{E}(Z^2)=\sum_{k=1}^{\infty}(2k-1)\mathbb{P}(Z\geq k)=\mu\,\frac{1+\zeta}{1-\zeta}
\end{align*}
Consequently, the limiting speed
\begin{equation}\label{eq:geometric-right-continuous-speed}
    v=(1-p)\mu=\frac{(1-p)(1-\rho)\zeta}{(1-\zeta)(1-\rho\zeta)}
\end{equation}

Having computed the limiting speed $v$ in the LLN, we now turn to the variance in the central limit theorem. During a generic cycle of length $L$, the maximum increases by $Z$, while the linear trend accounts for $vL$ units of progress. The difference $Z-vL$ therefore measures the fluctuation contributed by that cycle. Expanding its variance gives
\begin{equation}\label{example:variance}
    \sigma^2=\operatorname{Var}(Z-vL)
    =\operatorname{Var}(Z)+v^2\operatorname{Var}(L)-2v\operatorname{Cov}(Z,L)
\end{equation}

In the following, we compute this covariance. Write $\mu=\mu(p)$ and set
\begin{equation*}
    c_j:=\mathbb{E}(Z\mid J=j)=\mathbb{E}\left((\widehat{M}_j-R)^+\right)
\end{equation*}
The second equality follows from independence and shows that $c_j$ does not depend on $p$. Conditioning on $J$ gives
\begin{equation*}
    \mu(p)=\sum_{j=0}^{\infty}(1-p)p^j c_j
\end{equation*}
Since $0\leq c_j\leq j$, this series has radius of convergence of at least one and can be differentiated term by term for $p\in(0,1)$. Multiplying the series by $p$ before differentiating produces the factor $j+1$ needed for $L=J+1$. Thus
\begin{align*}
    \mathbb{E}(ZL)=(1-p)\sum_{j=0}^{\infty}(j+1)p^j c_j
    =(1-p)\frac{\mathrm{d}}{\mathrm{d}p}\left(\frac{p\mu(p)}{1-p}\right)
    =\frac{\mu}{1-p}+p\mu'(p)
\end{align*}
Subtracting $\mathbb{E}(Z)\mathbb{E}(L)=\mu/(1-p)$ yields
\begin{equation*}
    \operatorname{Cov}(Z,L)=p\mu'(p)
\end{equation*}
It remains to evaluate $\mu'(p)$. Recall that
\begin{equation*}
\mu(p)=\frac{(1-\rho)\zeta(p)}{(1-\zeta(p))(1-\rho\zeta(p))}
\end{equation*}
Since $\rho$ is fixed, the dependence on $p$ comes entirely through
$\zeta(p)$. To differentiate the mean reward, we therefore first
determine how this root varies with $p$. For this calculation, define
\begin{equation}
\label{eq:geometric-clt-auxiliary-constants}
D:=p\,\mathbb{E}\left(X\zeta^{-X}\right)
\end{equation}
Since $\zeta\in (0,1)$, this expectation is finite.

To justify differentiating the root, define $g(p,\zeta(p))=0$, where
\begin{equation*}
    g(p,s):=s-p\,\mathbb{E}(s^{1-X})
\end{equation*}
The function $g$ is continuously differentiable jointly in $(p,s)\in(0,1)^2$. For fixed $p$, the function $g(p,\cdot)$ is concave, with $g(p,\zeta)=0$ and $g(p,1)=1-p$. Using the concavity and \eqref{eq:right-continuous-root-equation}, we obtain
\begin{align*}
    \partial_s g(p,\zeta)=1-p\,\mathbb{E}\left((1-X)\zeta^{-X}\right)=D
\end{align*}
and
\begin{equation*}
    D\geq\frac{g(p,1)-g(p,\zeta)}{1-\zeta}=\frac{1-p}{1-\zeta}>0
\end{equation*}
The implicit function theorem given in \cite[Theorem 9.28]{Rudin1976}, together with uniqueness of the root,
therefore shows that $p\mapsto\zeta(p)$ is continuously differentiable.
Applying the chain rule to $g(p,\zeta(p))=0$ gives
\begin{equation*}
    D\zeta'(p)=\mathbb{E}(\zeta^{1-X})=\zeta/p,
    \quad\text{hence}\quad p\zeta'(p)=\zeta/D
\end{equation*}
We can now differentiate the mean reward $\mu$. Taking logarithms of
\eqref{eq:geometric-cycle-reward-first-two-moments} gives
\begin{equation*}
    \log\mu=\log(1-\rho)+\log\zeta-\log(1-\zeta)-\log(1-\rho\zeta)
\end{equation*}
Differentiating with respect to $p$ and substituting
$p\zeta'(p)=\zeta/D$, we obtain
\begin{align}\label{eq:geometric-cycle-reward-mean-derivative}
    \frac{p\mu'}{\mu}=p\zeta'\left(
       \frac{1}{\zeta}+\frac{1}{1-\zeta}
       +\frac{\rho}{1-\rho\zeta}\right)
       =\frac{1-\rho\zeta^2}{D(1-\zeta)(1-\rho\zeta)}
\end{align}
Recall that
\begin{equation*}
    \mathbb{E}(L)=\frac{1}{1-p},\quad
    \operatorname{Var}(L)=\frac{p}{(1-p)^2}
\end{equation*}
Together with \eqref{example:variance}, $v=(1-p)\mu$, and $\operatorname{Cov}(Z,L)=p\mu'(p)$, these identities give
\begin{equation*}
    \sigma^2=\mu\,\frac{1+\zeta}{1-\zeta}-(1-p)\mu^2-2p(1-p)\mu\mu'(p)
\end{equation*}
Substituting \eqref{eq:geometric-cycle-reward-mean-derivative} yields
\begin{equation}\label{eq:geometric-clt-variance}
    \sigma^2=\mu\,\frac{1+\zeta}{1-\zeta}-(1-p)\mu^2
    \left(1+\frac{2(1-\rho\zeta^2)}{D(1-\zeta)(1-\rho\zeta)}\right)
\end{equation}

\begin{corollary}
For the geometric relocation law and upward skip-free steps specified
above, let $\mu$ and $\sigma^2$ be given by \eqref{eq:geometric-cycle-reward-first-two-moments} and \eqref{eq:geometric-clt-variance}, respectively, and set
\begin{equation*}
v=(1-p)\mu=\frac{(1-p)(1-\rho)\zeta}{(1-\zeta)(1-\rho\zeta)}
\end{equation*}
where $\zeta\in(0,1)$ is the unique solution of \eqref{eq:right-continuous-root-equation}. Then
\begin{equation*}
\frac{S_n}{n}\xrightarrow[n\to\infty]{(\mathbb{P})}v,
\quad \frac{S_n-vn}{\sqrt n}
\xrightarrow[n\to\infty]{(d)} \mathcal{N}\left(0,(1-p)\sigma^2\right)
\end{equation*}
Both limits hold without any moment assumption on $X^-$. Moreover,
\begin{equation*}
\frac{S_n}{n}\xrightarrow[n\to\infty]{\mathrm{a.s.}}v
\quad \text{iff}\quad \mathbb{E}(X^-)<\infty
\end{equation*}
\end{corollary}

\begin{remark}
If here the relocation steps are still geometrically distributed and the ordinary steps are Bernoulli distributed with
\begin{equation*}
    \mathbb{P}(X=1)=a,\quad \mathbb{P}(X=-1)=1-a, \quad a\in(0,1]
\end{equation*}
then
\begin{equation*}
    \zeta=\frac{2pa}{1+\sqrt{1-4p^2a(1-a)}},\quad D=\sqrt{1-4p^2a(1-a)}
\end{equation*}
Since $X$ is bounded, the LLN and CLT hold. Substituting the above values of $\zeta$ and $D$ into our formulas gives the limiting speed $v$ and the cycle variance $\sigma^2$.

This example also illustrates how relocation changes the long-term
behaviour. Without relocation, the nearest-neighbour walk has speed
$\mathbb{E}(X)=2a-1$ by the classical LLN. With relocation, the limiting speed $v>0$ by \eqref{eq:geometric-right-continuous-speed} for every $a>0$. Thus, for $0<a<1/2$, the walk has negative speed without relocation and positive speed with relocation.

Finally, when $X=1$ and $R=0$ a.s, the formulas reduce to
\begin{equation*}
v=p,\quad \sigma^2=p
\end{equation*}
In this case, $S_n=\sum_{j=1}^n B_j$ is a sum of independent Bernoulli$(p)$ random variables. The limiting Gaussian variance $(1-p)\sigma^2=p(1-p)$ therefore agrees with the classical CLT.
\end{remark}

\section{Proofs of Theorem \ref{thm:stable-limit-theorem} and Theorem \ref{thm:stable-subordinator-limit}}
\label{sec:stable-fluctuations}

We now consider the heavy-tail case where $X^+$ and $R^-$ have finite means, while at least one of them has infinite variance. Write
\begin{equation*}
\overline{F}_X(x):=\mathbb{P}(X^+>x),\quad
\overline{F}_R(x):=\mathbb{P}(R^->x)
\end{equation*}
and recall the mixture tail
\begin{equation*}
\overline{F}_{mix}(x):=p\overline{F}_X(x)+(1-p)\overline{F}_R(x)
\end{equation*}
Our assumption is
\begin{equation}\label{regularly-varying-tail-assumptions}
\overline{F}_{mix}(x)\sim x^{-\alpha}\ell(x)\quad\text{as }x\to\infty
\end{equation}
where $\ell$ is slowly varying and $\alpha\in (1,2)$. Since
\begin{equation}\label{eq:component-tail-bounds}
\overline{F}_X(x)\leq\frac{\overline{F}_{mix}(x)}{p},\quad
\overline{F}_R(x)\leq\frac{\overline{F}_{mix}(x)}{1-p}
\end{equation}
both first moments are finite. Moreover, $\int_0^\infty x\overline{F}_{mix}(x)\,\mathrm{d}x=\infty$, so at least one of $X^+$ and $R^-$ has infinite second moment. By Lemma \ref{lem:cycle-reward-moments}, $v$ defined in \eqref{eq:velocity-cycle-definition} is therefore finite. We consider $\alpha\in(0,1)$ in Theorem \ref{thm:stable-subordinator-limit} and discuss the boundary cases in Remark \ref{remaining-regimes-of-alpha}.

Recall that we choose $x_0>0$ such that $\overline{F}_{mix}(x)>0$ for every
$x\geq x_0$, and
\begin{equation*}
a_n:=\inf\left\{x\geq x_0:\overline{F}_{mix}(x)\leq\frac{1}{n}\right\}
\end{equation*}
which implies
\begin{equation*}
n\overline{F}_{mix}(a_n)\xrightarrow{n\to\infty} 1
\end{equation*}

\begin{remark}\label{stable-normalization-growth}
The sequence $a_n$ has order $n^{1/\alpha}$ up to a slowly varying factor as $n\to\infty$. Indeed, since $\overline{F}_{mix}$ is regularly varying with index $-\alpha$, for every sufficiently small $\varepsilon>0$, there exist constants $c_\varepsilon,C_\varepsilon>0$ such that
\begin{equation*}
c_\varepsilon x^{-(\alpha+\varepsilon)}\leq\overline{F}_{mix}(x)\leq C_\varepsilon x^{-(\alpha-\varepsilon)}
\end{equation*}
for all sufficiently large $x$.

Recall that $a_n$ is the smallest level at which $\overline{F}_{mix}$ is at most $1/n$. The lower bound above shows that this level cannot be much smaller than $n^{1/(\alpha+\varepsilon)}$, while the upper bound shows that it cannot be much larger than $n^{1/(\alpha-\varepsilon)}$. Thus, for suitable constants $c_\varepsilon',C_\varepsilon'>0$
\begin{equation*}
c_\varepsilon'n^{1/(\alpha+\varepsilon)}\leq a_n\leq C_\varepsilon'n^{1/(\alpha-\varepsilon)}
\end{equation*}
for all sufficiently large $n$. Since $\varepsilon$ can be chosen arbitrarily small, we have
\begin{equation*}
a_n=n^{1/\alpha+o(1)}
\end{equation*}
\end{remark}

\begin{proof}[Proof of Theorem \ref{thm:stable-limit-theorem}]
We first check that $(G_n,\Delta{M}_n)_{n\geq1}$ is a Markov chain.
The transition formulas give
\begin{equation*}
(G_{n+1},\Delta{M}_{n+1})=
\begin{cases}
\left((G_n-X_{n+1})^+,(X_{n+1}-G_n)^+\right),& B_{n+1}=1\\[1mm]
(R_{n+1}^+,R_{n+1}^-),& B_{n+1}=0
\end{cases}
\end{equation*}
Since $B_{n+1},X_{n+1},R_{n+1}$ are independent of the past, the
distribution of the next pair depends on the past only through
the current gap $G_n$. This proves the Markov property.

At each relocation, the pair becomes $(R_n^+,R_n^-)$, independently
of its previous state. Choose $r$ with $\mathbb{P}(R=r)>0$.
A relocation of size $r$ sends the pair to $(r^+,r^-)$ from any
current state. Since this happens with the same positive probability
$(1-p)\mathbb{P}(R=r)$ at every step, the mean return time to this
state is finite. Another relocation of size $r$ also allows the
chain to stay there for one step.

From $(r^+,r^-)$, the chain can reach every state that is possible
after a relocation and subsequent ordinary moves. Conversely, a
relocation of size $r$ brings it back to $(r^+,r^-)$ from any such
state. The chain is therefore positive recurrent, aperiodic and irreducible.

We check the pair chain has a spectral gap by directly using \cite[Proposition 2.3]{CattiauxManouAbi2014}. Let $\widetilde{P}$ be the transition matrix of the pair chain and $\mu$ its invariant distribution. Under stationary distribution, take $h\in L^2(\mu)$ and write
\begin{equation*}
V:=h(G_2,\Delta{M}_2)
\end{equation*}
The conditional mean of $V$ after a relocation is independent of the
current state. Thus only the ordinary move, which occurs with
probability $p$, contributes to the variance of $\widetilde{P}h$. Conditional
variance and the law of total variance give
\begin{align*}
\operatorname{Var}_\mu(\widetilde{P}h)\leq p^2\operatorname{Var}(V\mid B_2=1) \leq p\operatorname{Var}(V)=p\operatorname{Var}_\mu(h)
\end{align*}
By \cite[Proposition 2.3]{CattiauxManouAbi2014}, it follows that
\begin{equation*}
\operatorname{Var}_\mu(\widetilde{P}^k h)
\leq p^k\operatorname{Var}_\mu(h)
\end{equation*}
Since $p<1$, this verifies the existence of the $L^2$ spectral gap required by \cite[Theorem 3.3]{CattiauxManouAbi2014}.

The increments are integrable, since
\begin{equation*}
\mathbb{E}_{\mu}(\Delta{M}_1)
\leq p\mathbb{E}(X^+)+(1-p)\mathbb{E}(R^-)<\infty
\end{equation*}
Thus, the ergodic theorem \cite[Theorem 6.2.1]{Durrett2019} yields
\begin{equation*} 
\frac{1}{n}\sum_{j=1}^n\Delta{M}_j\xrightarrow[n\to\infty]{\mathrm{a.s.}}
\mathbb{E}_{\mu}(\Delta{M}_1)
\end{equation*}
In light of \eqref{eq:maximum-finite-mean-lln}, we obtain $\mathbb{E}_{\mu}(\Delta{M}_1)=v$. Moreover
\begin{equation*}
\mathbb{E}_{\mu}\left(|\Delta{M}_{n+1}-v|\,\middle|\,G_n,\Delta{M}_n\right)
\leq p\mathbb{E}(X^+)+(1-p)\mathbb{E}(R^-)+v
\end{equation*}
This uniform bound verifies the additional conditional moment
assumption in \cite[Theorem 3.3]{CattiauxManouAbi2014} for the function $f$, which is defined as $(g,d)\mapsto d-v$, and it satisfies $\int f\mathrm{d}\mu=0$.

Under the stationary distribution of the pair chain, the tail of the increment of the running maximum is
\begin{equation*}
\mathbb{P}_\mu(\Delta{M}_1>x)
=p\int_{\mathbb{N}_0}\overline{F}_X(x+g)\,\pi(\mathrm{d}g)
+(1-p)\overline{F}_R(x)
\end{equation*}
Since both component tails are nonincreasing,
\begin{equation*}
\int_{\mathbb{N}_0}\overline{F}_{mix}(x+g)\,\pi(\mathrm{d}g)
\leq\mathbb{P}_\mu(\Delta{M}_1>x)
\leq\overline{F}_{mix}(x)
\end{equation*}
For each fixed $g\geq0$, regular variation gives
$\overline{F}_{mix}(x+g)/\overline{F}_{mix}(x)\to1$.
This ratio lies in $[0,1]$, so dominated convergence and the preceding bounds give
\begin{equation}\label{eq:stationary-increment-tail}
\mathbb{P}_\mu(\Delta{M}_1>x)\sim\overline{F}_{mix}(x)
\end{equation}
Subtracting the constant $v$ does not change this tail asymptotic, while $\Delta{M}_1-v\geq-v$. Hence, for every $x>0$
\begin{equation*}
n\mathbb{P}_\mu(\Delta{M}_1-v>a_nx)\longrightarrow x^{-\alpha},
\quad
n\mathbb{P}_\mu(\Delta{M}_1-v<-a_nx)\longrightarrow0
\end{equation*}

All the assumptions of \cite[Theorem 3.1 and Theorem 3.3]{CattiauxManouAbi2014} are now satisfied. Hence, under $\mathbb{P}_\mu$,
$a_n^{-1}\sum_{j=1}^n(\Delta M_j-v)$ converges to an $\alpha$-stable law. To identify its characteristic exponent, we use the truncated-centered form of the limit theorem. The tail limits give the L\'evy measure $\alpha x^{-\alpha-1}\mathbbm{1}_{(0,\infty)}(x)\,\mathrm{d}x$.
By \cite[Equation (3.1) and Theorem 4.1]{TyranKaminska2010},
the sum
\begin{equation*}
\frac{1}{a_n}\left(\sum_{j=1}^n(\Delta M_j-v)-n\mathbb{E}_\mu\left((\Delta M_1-v)\mathbbm{1}_{\{|\Delta M_1-v|\leq a_n\}}\right)\right)
\end{equation*}
converges to a law with characteristic exponent
\begin{equation*}
\alpha\int_0^\infty\left(e^{iux}-1-iux\mathbbm{1}_{\{x\leq1\}}\right)x^{-\alpha-1}\,\mathrm{d}x
\end{equation*}
To recover our original sum, we add back the truncated mean. Since $\mathbb{E}_\mu(\Delta M_1-v)=0$, \cite[Proposition 3.5]{CattiauxManouAbi2014} gives
\begin{equation*}
\frac{n}{a_n}\mathbb{E}_\mu\left((\Delta M_1-v)\mathbbm{1}_{\{|\Delta M_1-v|\leq a_n\}}\right)\longrightarrow -\frac{\alpha}{\alpha-1}
\end{equation*}
By Slutsky's theorem, this shifts the limiting law by
$-\alpha/(\alpha-1)$. Since
$\alpha\int_1^\infty x^{-\alpha}\,\mathrm{d}x
=\alpha/(\alpha-1)$, the characteristic exponent of $a_n^{-1}\sum_{j=1}^n(\Delta M_j-v)$ becomes
\begin{align*}
\alpha\int_0^\infty\left(e^{iux}-1-iux\right)x^{-\alpha-1}\,\mathrm{d}x
\end{align*}
This agrees with \eqref{introduction:stable-process-characteristic-function}.
Therefore, under $\mathbb{P}_\mu$
\begin{equation*}
\frac{1}{a_n}\sum_{j=1}^n(\Delta M_j-v)\xrightarrow[n\to\infty]{(d)}\mathcal{S}_\alpha(1)
\end{equation*}

The preceding limit was proved with the initial gap distributed according to $\pi$, whereas our original walk starts with $G_0=0$. To compare these initial conditions, use the same sequences $B$, $X$ and $R$ in both constructions. At the first relocation time $T_1$, both gaps become $R_{T_1}^+$, and both maximum increments equal $R_{T_1}^-$. The recursions then give identical gaps and maximum increments at every subsequent time.

Thus, for $n\geq T_1$, the two sums of maximum increments differ by a fixed random contribution from the steps before $T_1$. This contribution is finite almost surely because $T_1<\infty$ almost surely. Dividing it by $a_n\to\infty$ therefore gives zero in the limit. By Slutsky's theorem, the original walk also satisfies
\begin{equation*}
\frac{M_n-vn}{a_n}
\xrightarrow[n\to\infty]{(d)}\mathcal{S}_\alpha(1)
\end{equation*}
Finally, $G_n/a_n\to0$ in probability by
Lemma \ref{lem:gap-negligibility}. Since $S_n=M_n-G_n$,
Slutsky's theorem proves \eqref{stable-limit-conclusion}.
\end{proof}

\begin{proof}[{Proof of Theorem \ref{thm:stable-subordinator-limit}}]
Let $\widetilde{P}$ and $\mu$ denote the transition kernel and invariant law of the pair chain $(G_n,\Delta M_n)$. The Markov chain properties and spectral gap established in the proof of Theorem \ref{thm:stable-limit-theorem} remain valid. We first work under the stationary law $\mathbb{P}_\mu$.

To apply \cite[Theorem~3.4]{CattiauxManouAbi2014}, take $f(g,d)=d$ and choose $0<r<\alpha$. Regular variation of $\overline{F}_{mix}$ and the bounds \eqref{eq:component-tail-bounds} give $\mathbb{E}((X^+)^r)<\infty$ and $\mathbb{E}((R^-)^r)<\infty$. Hence
\begin{align*}
\widetilde{P}(|f|^r)(g,d)
=\mathbb{E}_\mu\left((\Delta M_{n+1})^r\,\middle|\,G_n=g,\Delta M_n=d
\right)\leq p\mathbb{E}((X^+)^r)+(1-p)\mathbb{E}((R^-)^r)=:C_r<\infty
\end{align*}
This bound is uniform in $(g,d)$. Since $\mu$ is the invariant distribution of the pair chain
\begin{equation*}
\int |f|^r\,\mathrm{d}\mu=\int \widetilde{P}(|f|^r)\,\mathrm{d}\mu\leq C_r
\end{equation*}
so $f\in L^r(\mu)$. The uniform bound also gives $\widetilde{P}(|f|^r)\in L^{1+\beta}(\mu)$ for every $\beta>0$. Choosing $\beta>\alpha/r-1$ therefore verifies both moment conditions.

The argument proving \eqref{eq:stationary-increment-tail} also holds for $\alpha\in(0,1)$, so $n\mathbb{P}_\mu(\Delta M_1>a_nx)\to x^{-\alpha}$ for every $x>0$. Thus, \cite[Theorem 3.1 and Theorem 3.4]{CattiauxManouAbi2014} give a stable limit for $a_n^{-1}\sum_{j=1}^n \Delta M_j$ under $\mathbb{P}_{\mu}$. We identify its characteristic exponent using the same centering calculation as in the proof of Theorem \ref{thm:stable-limit-theorem}. The resulting exponent is
\begin{equation*}
\alpha\int_0^\infty \left(e^{iux}-1\right)x^{-\alpha-1}\,\mathrm{d}x
\end{equation*}
which is the exponent of $\mathcal{S}'_\alpha(1)$.

The coupling argument from the proof of Theorem \ref{thm:stable-limit-theorem} shows that the same limit holds under the original initial condition, i.e., $G_0=0$. Thus
\begin{equation*}
\frac{M_n}{a_n}
\xrightarrow[n\to\infty]{(d)}\mathcal{S}'_\alpha(1)
\end{equation*}
Finally, Lemma \ref{lem:gap-negligibility} gives
$G_n/a_n\to0$ in probability.
The identity $S_n=M_n-G_n$ and Slutsky's theorem complete the proof.
\end{proof}

\begin{remark}\label{remaining-regimes-of-alpha}
At $\alpha=1$, the mean may be finite or infinite, depending on the slowly varying factor $\ell$,, and stable limits generally require truncated centering. At $\alpha=2$, the finite variance case is covered by Theorem \ref{thm:central-limit-theorem}, while the infinite variance case requires a separate analysis of truncated second moments. We do not discuss these boundary cases further.
\end{remark}

\section*{Acknowledgement and Declaration} 
I would like to thank my supervisor Jean Bertoin for his helpful suggestions on improving the quality of the paper. And ChatGPT 5.6 was used for language editing during the preparation of this paper.

\noindent 

\end{document}